\documentclass[12pt,letterpaper]{article}
\usepackage[margin=1in]{geometry}
\usepackage{amsmath,amssymb,amsthm}
\usepackage{enumitem}
\usepackage[unicode,colorlinks=true,linkcolor=blue,citecolor=blue,urlcolor=blue]{hyperref}
\hypersetup{
  pdftitle={Slicing Boolean Edges by Hypersurfaces of Bounded Degree},
  pdfauthor={Chun-Kai Tseng, Alexander Volberg}
}

\newtheorem{theorem}{Theorem}[section]
\newtheorem{lemma}[theorem]{Lemma}

\newtheorem{proposition}[theorem]{Proposition}
\theoremstyle{remark}
\newtheorem{remark}[theorem]{Remark}
\numberwithin{equation}{section}

\newcommand{\C}{\mathcal C}
\newcommand{\D}{\mathcal D}
\newcommand{\E}{\mathbb E}
\newcommand{\Prob}{\mathbb P}

\newcommand{\flip}[2]{#1^{\oplus #2}}
\newcommand{\ip}[2]{\langle #1,#2\rangle}
\newcommand{\TV}{\mathrm{TV}}
\newcommand{\arxiv}[1]{\mbox{\href{https://arxiv.org/abs/#1}{arXiv:#1}}}

\allowdisplaybreaks[1]
\title{Slicing Boolean Edges by Hypersurfaces\\ of Bounded Degree}
\author{Chun-Kai Tseng and Alexander Volberg}
\date{December 2026}

\begin{document}
\maketitle

\begin{abstract}
We study how many hypersurfaces of degree at most $d$ are needed to
slice every edge of the $n$-dimensional Boolean cube. We say that
$\{q=0\}$ slices an edge if $q$ takes opposite signs at its endpoints where $q$ is a multilinear polynomial.
For every fixed $d\ge 1$, we prove a lower bound of order
$n\log\log(4n)/\log^3(2n)$. The coefficients of the polynomials are
arbitrary.

The proof replaces each polynomial value by a tensor product of two-dimensional vectors at geometric scales. A sign change for which at least one of the two endpoint values is sufficiently large forces a definite angle between the vectors associated with the two endpoints. The main work is to obtain simultaneous lower bounds on normalized polynomial values on a suitable subcube, for one common weighted probability measure. We explain in detail how restrictions, Fourier energy, deletion of tensor factors and a finite maximization accomplish this. The final estimate uses Hilbert space geometric estimates and Fourier side energy estimate together.A previous paper \cite{tv} treated the case when polynomials are random and independent. The answer is slightly better in the random case. Also the proof is much easier in the random case.
\end{abstract}

\tableofcontents

\section{Introduction}

How many hyperplanes are needed to slice every edge of the
$n$-dimensional Boolean cube? Write $Q_n=\{-1,1\}^n$ and let
$\flip{x}{i}$ be obtained from $x\in Q_n$ by flipping its $i$th
coordinate. By an edge we mean the line segment $[x,\flip{x}{i}]$.
We say that a hypersurface \emph{slices} an edge if it meets its
relative interior without containing the whole edge.

Counting the edges sliced by a single hyperplane gives a lower
bound of order $\sqrt n$ by a result of O'Neil~\cite{oneil}.
Yehuda and Yehudayoff~\cite{yy} improved the lower bound to
$\Omega(n^{0.51})$. Klein~\cite{klein} proved a lower bound of
$\Omega(n^{2/3}/(\log n)^{4/3})$, and Sauermann and Xu~\cite{sx}
improved it to $\Omega(n^{13/19}/(\log n)^{32/19})$.
More recently, Xie~\cite{xie} obtained a lower bound of
$n^{1-C/\sqrt{\log n}}$ for an absolute constant $C>0$.
Wang and Zhang~\cite{wz} proved a lower bound of order $n/\log(2n)$.

What happens if we replace hyperplanes by hypersurfaces of degree
two? A single sphere
\[
                       x_1^2+\cdots+x_n^2=n-\tfrac12
\]
slices every edge. Indeed, on any edge all but one of the coordinates
are fixed at $\pm1$. If $t$ denotes the remaining coordinate, the
equation of the sphere reduces to $n-1+t^2=n-\tfrac12$. Thus the
sphere crosses each edge twice, at $t=\pm1/\sqrt2$.

For this reason we restrict ourselves to hypersurfaces defined by
real multilinear polynomials. For such a polynomial $q$, the
restriction to an edge is affine. More precisely,
\[
 q\bigl((1-t)x+t\flip{x}{i}\bigr)
   =(1-t)q(x)+tq(\flip{x}{i}),\qquad 0\le t\le1.
\]
Thus $\{q=0\}$ slices $[x,\flip{x}{i}]$ precisely when this
affine function has a unique zero in $(0,1)$, or equivalently, when
\[
                          q(x)q(\flip{x}{i})<0.
\]

Let $S_d(n)$ denote the least number of hypersurfaces defined by
real multilinear polynomials of degree at most $d$ needed to slice
every edge of $Q_n$. The average sensitivity bound of $8d\sqrt n$
in~\cite{average} gives $S_d(n)\ge\sqrt n/(8d)$. Indeed, each
edge sliced by $\{q=0\}$ contributes to the sensitivity of
$\operatorname{sgn} q$ at both endpoints, where we take
$\operatorname{sgn}(0)=1$. Thus one such hypersurface slices at
most an $8d/\sqrt n$ fraction of all the edges.

In~\cite{tv} we studied quadratic hypersurfaces with Gaussian
quadratic and linear coefficients. We proved that if
$m\le c n/\log n$, then with high probability every choice of the
$m$ thresholds leaves some edge unsliced. Here we allow arbitrary
coefficients and consider multilinear polynomials of any fixed
degree $d$.

We write $[m]=\{1,\ldots,m\}$ and take all logarithms to base two.
The implicit constants in $\lesssim_d$, $\gtrsim_d$ and $\asymp_d$
depend only on $d$. Our main result is the following:

\begin{theorem}\label{thm:main}
For every integer $d\ge1$ there is a constant $C_d>0$ such that
if $q_1,\ldots,q_m$ are real multilinear polynomials of degree at
most $d$ and the hypersurfaces $\{q_j=0\}$, $j\in[m]$, slice every
edge of $Q_n$, then
\begin{equation}\label{eq:main}
           n\le C_d\,m\,\frac{\log^3(2m)}{\log\log(4m)}.
\end{equation}
In particular,
\[
           S_d(n)\gtrsim_d\frac{n\log\log(4n)}{\log^3(2n)}.
\]
\end{theorem}

For the upper bound, partition $[n]$ into $s=\lceil n/d\rceil$
nonempty sets $I_1,\ldots,I_s$ of size at most $d$. The map
\[
 x\longmapsto
 \left(\prod_{i\in I_1}x_i,\ldots,\prod_{i\in I_s}x_i\right)
\]
sends each edge of $Q_n$ onto an edge of $Q_s$. Indeed, if the
varying coordinate belongs to $I_k$, then the $k$th product varies
from $-1$ to $1$ or vice versa, while all the others remain fixed.
Thus, if the hyperplanes
$\{\sum_{k=1}^s a_{jk}y_k=t_j\}$, $1\le j\le S_1(s)$, slice every
edge of $Q_s$, the hypersurfaces
\[
             \left\{\sum_{k=1}^s a_{jk}\prod_{i\in I_k}x_i=t_j\right\},
             \qquad 1\le j\le S_1(s),
\]
slice every edge of $Q_n$. The polynomials on the left are
multilinear of degree at most $d$, so $S_d(n)\le S_1(s)$.

The $s$ coordinate hyperplanes give $S_1(s)\le s$.
Soiffer et al.~\cite[Theorem~1]{soiffer} proved that
$S_1(s)\le 4s/5+1$. In particular, taking $d=2$ and
$s=\lceil n/2\rceil$ and applying Theorem~\ref{thm:main}, we obtain
\[
 c\,\frac{n\log\log(4n)}{\log^3(2n)}
       \le S_2(n)\le \frac45\left\lceil\frac n2\right\rceil+1
       =\frac{2n}{5}+O(1).
\]

As in Wang and Zhang~\cite{wz}, we use the fact that the normalized
Fourier energy of a polynomial is bounded by its degree. We apply
this estimate to a vector-valued polynomial $F$ constructed from the
$q_j$. The proof has four steps. In Remark~\ref{rem:strategy}
we explain how we arrived at them.

\begin{enumerate}[label=\textbf{Step \arabic*.},leftmargin=*,itemsep=4pt]
\item Fix $b\ge2$ and $B_j>0$ with $B_j\ge\max|q_j|$ on the cube
under consideration. Form $F$ by taking the tensor product of
$(b^{-\ell},q_j/B_j)$, up to normalization, over $j\in[m]$ and
$1\le\ell\le K_j$. In Section~\ref{sec:tensor} we bound the
dimension of the cube under the following assumption. For every
$x$ in a set of large measure, each edge incident to $x$ is sliced
by some $\{q_j=0\}$ with $|q_j(x)|\ge b^{-K_j}B_j$.

\item Give each vertex mass proportional to $\|F(x)\|^2$. To estimate
the measure of the set where $|q_j|$ is small, we compare the squared
$L^2$ norms of the tensor products with and without the factors
corresponding to $q_j$. In Section~\ref{sec:restriction} we estimate
how much these ratios can increase when we fix coordinates.

\item Start with $A=\varnothing$. Given a set $A$ of selected
indices, fix some coordinates and take $B_j$ to be the maximum of
$|q_j|$ on the resulting subcube for each $j\notin A$.
In Section~\ref{sec:selection} we choose a new family $A'$ with
$|A'|-|A|\ge c_d(m-|A|)$ for which we still control these ratios.
This is the main step of the proof.

\item Repeat Step 3 until $A=[m]$.
In Section~\ref{sec:completion} we apply Lemma~\ref{lem:edges} on
the resulting subcube and add back the number of coordinates fixed
in the course of the proof.
\end{enumerate}

\section{A tensor product estimate for sliced edges}\label{sec:tensor}

We would like a single polynomial to detect a change of sign of
any one of the $q_j$ along an edge. A first idea is to take
$\prod_{j=1}^m q_j$. But if two of the polynomials change sign and
the others keep their signs, the product has the same sign at both
endpoints. We shall use a vector-valued polynomial instead.

Let $u$ and $u'$ be the values of a polynomial at the two endpoints
of an edge, and suppose $uu'<0$. Consider the vectors $(a,u)$ and
$(a,u')$ with $a>0$. If $a=|u|$, the angle between them lies between
$\pi/4$ and $3\pi/4$, meaning that there are away from being parallel, regardless of the size of $u'$. Equivalently,
the absolute value of their normalized inner product is at most
$1/\sqrt{2}$.

Of course, $|u|$ varies from vertex to vertex, and we also see from the above that it is important
to have a and u having roughly the same order. We therefore take
$a$ to run through $b^{-1},\ldots,b^{-k}$. For every
$b^{-k}\le |u|\le1$, one of these choices satisfies $a\le |u|\le ba$.

Fix $b\ge 2$. For an integer $k\ge 1$ put
\begin{equation}\label{eq:vector}
 v_k(u)=\bigotimes_{\ell=1}^k
       \frac{(b^{-\ell},u)}{\sqrt{1+b^{-2\ell}}},
 \qquad
 w_k(u)=\|v_k(u)\|^2
       =\prod_{\ell=1}^k\frac{b^{-2\ell}+u^2}{1+b^{-2\ell}}.
\end{equation}
We normalize each vector so that $w_k(1)=1$. For $|u|\le 1$,
\begin{equation}\label{eq:weight}
 |u|^{2k}\le w_k(u)\le 1,\qquad
 |u|\le b^{-k}\ \Longrightarrow\ w_k(u)\le b^{-k^2}.
\end{equation}
Indeed, each factor in $w_k(u)$ lies between $u^2$ and $1$.
If $|u|\le b^{-k}$, then $b^{-2\ell}+u^2\le 2b^{-2\ell}$ for
every $\ell\le k$. Multiplication gives
$w_k(u)\le 2^k b^{-k(k+1)}\le b^{-k^2}$.

The inner product of two pure tensors is the product of the inner
products of the corresponding factors. Thus it suffices to bound
the absolute value of the normalized inner product at one scale.

\begin{lemma}\label{lem:angle}
Suppose that $uu'<0$ and $b^{-k}\le |u|\le 1$. Then
\[
  |\ip{v_k(u)}{v_k(u')}|
       \le\frac{b}{\sqrt{1+b^2}}\,\|v_k(u)\|\|v_k(u')\|.
\]
\end{lemma}

\begin{proof}
Choose $1\le\ell\le k$ such that $1\le b^\ell|u|\le b$.
Put $s=b^\ell|u|$ and $t=b^\ell|u'|$. The absolute value of the
normalized inner product of the $\ell$th factors is
\[
 \frac{|1-st|}{\sqrt{1+s^2}\sqrt{1+t^2}}
 \le \frac{s}{\sqrt{1+s^2}}\le\frac{b}{\sqrt{1+b^2}},
\]
where we used $|1-st|\le\max\{1,st\}\le s\sqrt{1+t^2}$.
Cauchy--Schwarz bounds each of the other factors by one.
\end{proof}

We now estimate the total energy of a vector-valued polynomial.
Let $\C$ be a subcube of $Q_n$ obtained by fixing some coordinates
and let $I=I(\C)$ be the set of free coordinates. For a function
$F$ on $\C$ with values in a finite-dimensional Euclidean space, write
\[
 F(x)=\sum_{S\subseteq I}\widehat F(S)\chi_S(x),\qquad
 \chi_S(x)=\prod_{i\in S}x_i,\qquad
 \widehat F(S)=\E_{\C}[F(x)\chi_S(x)].
\]
Here $\Prob_{\C}$ is the uniform probability measure on $\C$ and
$\E_{\C}$ is the corresponding expectation. We write $\|F(x)\|$
for the Euclidean norm at $x$. Applying Parseval's identity to each
component gives
\[
 \|F\|_{L^2(\C)}^2=\E_{\C}\|F(x)\|^2
                  =\sum_{S\subseteq I}\|\widehat F(S)\|^2.
\]
For $F\not\equiv0$ we denote its Boolean degree by
$\deg F=\max\{|S|:\widehat F(S)\ne0\}$. We put
\[
 e_i(F;\C)=\frac{\E_{\C}\|F(x)-F(\flip{x}{i})\|^2}
                    {4\|F\|_{L^2(\C)}^2},
 \qquad
 \D(F;\C)=\sum_{i\in I}e_i(F;\C).
\]
In the terminology of Boolean analysis, $e_i(F;\C)$ is the
influence of the $i$th coordinate on $F/\|F\|_{L^2(\C)}$ and
$\D(F;\C)$ is its total influence. We shall also refer to these
quantities as the normalized energy in direction $i$ and the total
normalized energy, respectively. For instance, if $F$ takes values
in $\{-1,1\}$, then $e_i(F;\C)=\Prob_{\C}\{F(x)\ne F(\flip{x}{i})\}$.

Only the characters with $i\in S$ change sign when we flip $x_i$.
Thus
\[
 \frac14\E_{\C}\|F(x)-F(\flip{x}{i})\|^2
   =\E_{\C}\left\|\sum_{S\ni i}\widehat F(S)\chi_S(x)\right\|^2
   =\sum_{S\ni i}\|\widehat F(S)\|^2.
\]
Summing over $i$ and dividing by $\|F\|_{L^2(\C)}^2$, we obtain
\begin{equation}\label{eq:fourier}
 \D(F;\C)=
 \frac{\sum_{S\subseteq I}|S|\,\|\widehat F(S)\|^2}
      {\sum_{S\subseteq I}\|\widehat F(S)\|^2}\le\deg F.
\end{equation}

Take $A\subseteq[m]$. For each $j\in A$ fix an integer $K_j\ge 1$
and a number $B_j>0$ such that $B_j\ge\max_{x\in\C}|q_j(x)|$. Put
\begin{equation}\label{eq:tensor}
 F_A(x)=\bigotimes_{j\in A}v_{K_j}\left(\frac{q_j(x)}{B_j}\right),
 \qquad
 W_A(x)=\|F_A(x)\|^2
       =\prod_{j\in A}w_{K_j}\left(\frac{q_j(x)}{B_j}\right).
\end{equation}
In each component of $F_A$, the $K_j$ factors corresponding to $j$
contribute a constant multiple of $q_j^{r_j}$ for some
$0\le r_j\le K_j$. Hence each component has degree at most
$d\sum_{j\in A}K_j$. Reducing the powers of the free coordinates
by $x_i^2=1$ can only decrease the degree, so
\begin{equation}\label{eq:degree}
                 \deg F_A\le d\sum_{j\in A}K_j.
\end{equation}

In the proof of the next lemma we bound
$\|F_A(x)-F_A(\flip{x}{i})\|^2$ from below by a multiple of $W_A(x)$.
It is therefore natural to give each vertex mass proportional to
$W_A(x)$. Since $0<W_A(x)\le1$, we may put
\begin{equation}\label{eq:measure}
 Z_A(\C)=\E_{\C}W_A(x)=\|F_A\|_{L^2(\C)}^2,\qquad
 d\mu_{A,\C}(x)=\frac{W_A(x)}{Z_A(\C)}\,d\Prob_{\C}(x).
\end{equation}
We write $\mu_A$ when the cube is understood. Empty products are one.
In particular, $\mu_{\varnothing,\C}=\Prob_{\C}$.

\begin{lemma}\label{lem:edges}
Let $E\subseteq\C$ with $\mu_A(E)\ge\theta>0$. Suppose that for
every $x\in E$ and every $i\in I$ there exists $j=j(x,i)\in A$
such that
\[
 q_j(x)q_j(\flip{x}{i})<0
 \quad\text{and}\quad
 |q_j(x)|\ge b^{-K_j}B_j.
\]
Then
\[
             |I|\le\frac{4(1+b^2)d}{\theta}\sum_{j\in A} K_j.
\]
\end{lemma}

\begin{proof}
Fix $i\in I$ and $x\in E$ and choose $j=j(x,i)$ as in the hypothesis.
Put $u=q_j(x)/B_j$ and $u'=q_j(\flip{x}{i})/B_j$. We have $uu'<0$
and $b^{-K_j}\le |u|\le1$. Applying Lemma~\ref{lem:angle} to the
$j$th tensor factor and Cauchy--Schwarz to the others, we obtain
\[
 |\ip{F_A(x)}{F_A(\flip{x}{i})}|
     \le \frac{b}{\sqrt{1+b^2}}\|F_A(x)\|\|F_A(\flip{x}{i})\|.
\]
Completing the square in $\|F_A(\flip{x}{i})\|$ gives
\[
 \|F_A(x)-F_A(\flip{x}{i})\|^2
       \ge \left(1-\frac{b^2}{1+b^2}\right)\|F_A(x)\|^2
       =\frac{W_A(x)}{1+b^2}.
\]
Taking the uniform average over $\C$ and keeping only $x\in E$,
we obtain
\[
 e_i(F_A;\C)\ge
 \frac{\E_{\C}[\mathbf 1_E(x)W_A(x)]}{4(1+b^2)Z_A(\C)}
      =\frac{\mu_A(E)}{4(1+b^2)}.
\]
Sum over $i\in I$ and apply~\eqref{eq:fourier} and~\eqref{eq:degree}.
\end{proof}

\begin{remark}
The most direct attempt would take $\C=Q_n$, $A=[m]$ and $K_j=K$
for all $j$. This should not be confused with the actual inductive
choice below: there we start with $A=\varnothing$, while $A=[m]$ is
reached only at the last step.
At a given vertex $x$, the polynomial that slices the edge
$[x,\flip{x}{i}]$ may depend on $i$. We therefore ask that
$|q_j(x)|>b^{-K}B_j$ for \emph{every} $j\in[m]$. If this holds on
a set of $\mu_A$-measure at least $\theta$, then, assuming all edges
are sliced, Lemma~\ref{lem:edges} gives
\[
             m\ge \frac{\theta n}{4(1+b^2)dK}.
\]
The difficulty is to keep $\theta$ bounded below without taking too
many scales. We shall do this on a subcube and estimate how many
coordinates we have to fix.
\end{remark}

\section{Choosing a subcube}\label{sec:restriction}

We now turn to the proof of Theorem~\ref{thm:main}. We may assume
$m\le n$, since otherwise~\eqref{eq:main} is immediate. We may also
assume that each $q_j$ is nonzero at every vertex. Indeed, a
sufficiently small perturbation of the constant term preserves all
strict sign changes, and there are only finitely many values to avoid.
From now on we take $K_j=K$ for all $j$.

Let $\C$ be a subcube of $Q_n$ and let $A\subseteq[m]$. For $j\in A$
put
\begin{equation}
\label{EA}
 E_j=\{x\in\C:|q_j(x)|>b^{-K}B_j\},\qquad
 E_A=\bigcap_{j\in A} E_j.
\end{equation}
Our goal is to find a subcube and a choice of the $B_j$ for which
$\mu_A(E_A)\ge 1/2$ when $A=[m]$. We start with $A=\varnothing$
and increase the number of selected polynomials at each step.

For $P\ge0$ we consider the condition
\begin{equation}\label{eq:deletion}
 Z_{A\setminus U}(\C)\le 2^{P|U|} Z_A(\C)
 \qquad\text{for every } U\subseteq A.
\end{equation}
When we pass to a subcube, we keep $B_j$ fixed for each $j\in A$,
even if the maximum of $|q_j|$ decreases. Likewise, we use the same
$B_j$ on both sides of~\eqref{eq:deletion} for $j\in A\setminus U$.
Since each factor of $W_A$ is at most one,
removing factors can only increase the weight. Thus
\eqref{eq:deletion} bounds the increase in its average in terms of
how many indices we remove. For $A=\varnothing$ it holds with $P=0$.

Let us see how~\eqref{eq:deletion} helps us estimate $\mu_A(E_A)$.
Fix $j\in A$. By~\eqref{eq:tensor},
\[
 W_A(x)=w_K\left(\frac{q_j(x)}{B_j}\right)W_{A\setminus\{j\}}(x).
\]
On $E_j^c$ we have $|q_j(x)|/B_j\le b^{-K}$. By~\eqref{eq:weight}
the factor corresponding to $j$ is then at most $b^{-K^2}$.
Consequently,
\begin{align*}
 \mu_A(E_j^c)
 &=\frac{\E_{\C}[\mathbf 1_{E_j^c}(x)W_A(x)]}{Z_A(\C)}\\
 &=\frac{1}{Z_A(\C)}\E_{\C}\!\left[
    \mathbf 1_{E_j^c}(x)\,w_K\left(\frac{q_j(x)}{B_j}\right)
                      W_{A\setminus\{j\}}(x)\right]\\
 &\le \frac{b^{-K^2}}{Z_A(\C)}
         \E_{\C}[\mathbf 1_{E_j^c}(x)W_{A\setminus\{j\}}(x)]\\
 &\le b^{-K^2}\frac{Z_{A\setminus\{j\}}(\C)}{Z_A(\C)}
 \le b^{-K^2}2^P.
\end{align*}
Since
$E_A^c=\bigcup_{j\in A} E_j^c$, we obtain
\begin{equation}\label{eq:goodset}
 \mu_A(E_A)\ge 1-\sum_{j\in A}\mu_A(E_j^c)
                    \ge 1-|A|\,2^P b^{-K^2}.
\end{equation}

\begin{remark}\label{rem:singletons}
In fact, in Section~\ref{sec:completion} we only need~\eqref{eq:deletion}
for $A=[m]$ and $U$ a singleton. We formulate~\eqref{eq:deletion}
for all subsets $U$ of $A$ because it is easier to carry out the
induction in this form, as we shall see in the proof of
Proposition~\ref{prop:enlarge}.
\end{remark}

In Section~\ref{sec:selection} we shall need $\mu_A$ to change little
when we flip any one of the free coordinates. To this end we fix
coordinates of large influence. The use of a decision tree is
related to Kane's regularity argument for polynomial threshold
functions~\cite{Kane}. Here we choose the branch at each
step according to the measure in~\eqref{eq:measure}.

\begin{lemma}\label{lem:restrict}
Suppose that~\eqref{eq:deletion} holds on $\C$. For every
$\varepsilon>0$ there is a subcube $\C'\subseteq\C$ obtained by
fixing at most $4dmK/\varepsilon$ additional coordinates such that
\begin{align}
 e_i(F_A;\C')&\le\varepsilon
                &&\text{for every }i\in I(\C'),\label{eq:small}\\
 \frac{Z_{A\setminus U}(\C')}{Z_A(\C')}
          &\le 2^{(P+\log(8m))|U|}
                &&\text{for every }U\subseteq A.\label{eq:inherited}
\end{align}
\end{lemma}

\begin{proof}
Choose once and for all a random point $X$ according to $\mu_{A,\C}$.
Starting with $C=\C$,
take the first free coordinate $i$ for which $e_i(F_A;C)>\varepsilon$
and reveal $X_i$. Replace $C$ by the child
$C_{X_i}$, where $C_\sigma=\{x\in C:x_i=\sigma\}$ for $\sigma=\pm1$.
We continue with the same sampled point. Conditioned on reaching the
current cube $C$, the law of $X$ is $\mu_{A,C}$. Equivalently, at every
stage the next branch is chosen according to this conditional law.
Repeat the procedure until no such coordinate remains. Denote the
terminal cube by $C_*$ and the number of coordinates revealed by $N$.
By construction, every terminal cube satisfies~\eqref{eq:small}.

We write $\Prob_{A,\C}$ and $\E_{A,\C}$ for probability and expectation
with respect to this random path (equivalently, with respect to the
original choice $X\sim\mu_{A,\C}$).

\medskip
\noindent\emph{The number of fixed coordinates.}
Conditioned on reaching $C$, the law of $X$ is $\mu_{A,C}$.
The probability of choosing $C_\sigma$ is therefore
\begin{equation}\label{eq:branch-probability}
 \Prob_{A,\C}\{C_{\mathrm{next}}=C_\sigma
          \mid C_{\mathrm{current}}=C\}
              =\frac{Z_A(C_\sigma)}{2Z_A(C)}.
\end{equation}
For every $k\in I(C)\setminus\{i\}$ we have
\begin{align*}
 \sum_{\sigma=\pm1}\frac{Z_A(C_\sigma)}{2Z_A(C)}
                        e_k(F_A;C_\sigma)
 &=\frac{1}{8Z_A(C)}
    \sum_{\sigma=\pm1}\E_{C_\sigma}
            \|F_A(x)-F_A(\flip{x}{k})\|^2\\
 &=e_k(F_A;C).
\end{align*}
Thus the conditional expectation of the total energy on the next
cube is $\D(F_A;C)-e_i(F_A;C)$, since we reveal $X_i$. Each time
we reveal a coordinate, the expected decrease is at least
$\varepsilon$. Since $N\le n$, we may sum over the levels of the
tree and take expectations to obtain
\[
 \varepsilon\E_{A,\C} N
 \le \D(F_A;\C)-\E_{A,\C}\D(F_A;C_*)
 \le dK|A|\le dmK.
\]
By Markov's inequality,
$\Prob_{A,\C}\{N>4dmK/\varepsilon\}\le 1/4$.

\vspace{0.5em} \medskip

\noindent\emph{The ratios on the terminal cube.}
For each leaf $V$ of the tree, multiplying the transition
probabilities in~\eqref{eq:branch-probability} along the unique path
from $\C$ to $V$ gives
\begin{equation}\label{eq:leaf-probability}
 \Prob_{A,\C}\{C_* = V\}=\mu_{A,\C}(V)
             =\frac{|V|}{|\C|}\frac{Z_A(V)}{Z_A(\C)}.
\end{equation}
Thus, for any fixed $U\subseteq A$, using
\eqref{eq:leaf-probability} and the partition of $\C$ into leaves gives
\begin{equation}\label{eq:ratios}
 \E_{A,\C}\left[\frac{Z_{A\setminus U}(C_*)}{Z_A(C_*)}\right]
   =\sum_{V\text{ a leaf}}\frac{Z_{A\setminus U}(V)}{Z_A(V)} \ \frac{|V|}{|\C|}
                   \frac{Z_{A}(V)}{Z_A(\C)}
   =\sum_{V\text{ a leaf}}\frac{|V|}{|\C|}
                   \frac{Z_{A\setminus U}(V)}{Z_A(\C)}
   =\frac{Z_{A\setminus U}(\C)}{Z_A(\C)}.
\end{equation}
By~\eqref{eq:deletion} and Markov's inequality, the probability that
\eqref{eq:inherited} fails for at least one $U$ is bounded by
\[
 \sum_{\varnothing\ne U\subseteq A}(8m)^{-|U|}
     =\left(1+\frac{1}{8m}\right)^{|A|}-1
     \le e^{1/8}-1<\frac14.
\]
Hence with $\Prob_{A,\C}$-probability greater than $1/2$ the terminal cube has
both required properties and $N\le 4dmK/\varepsilon$. Choose any
such cube for $\C'$.
\end{proof}

\begin{remark}
To summarize, suppose that~\eqref{eq:deletion} holds on $\C$.
By a random restriction we obtain a subcube $\C'$ on which $F_A$
has small influence in each free coordinate. Moreover, $\C'$ inherits
\eqref{eq:deletion} with a slightly larger exponent. The decrease in
expected total energy controls the number of coordinates we fix.
\end{remark}

\section{Enlarging the family of polynomials}\label{sec:selection}

We now want to include more polynomials in our family. Put
\begin{equation}\label{eq:parameters}
 L=\lceil\log(2n)\rceil,\qquad h=2d+1,\qquad
 \beta=2^{-d-1},\qquad \varepsilon=\left(\frac{\beta}{2d}\right)^2.
\end{equation}

\begin{lemma}\label{lem:level}
Suppose that~\eqref{eq:small} holds on $\C'$ and write
$\mu_A=\mu_{A,\C'}$. Let $q$ be a polynomial of degree at most
$d$ with $B=\max_{x\in\C'}|q(x)|>0$. Then
\begin{equation}\label{eq:level}
             \mu_A\{|q|\ge 2^{-hL}B\}\ge\beta.
\end{equation}
\end{lemma}

\begin{proof}
We shall find a set $S$ of at most $d$ free coordinates such that,
however we fix the coordinates outside $S$, at least one choice of the
signs inside $S$ makes $|q|$ large. We will then see how much the
measure changes if we choose the signs in $S$ uniformly.

\vspace{0.5em}\medskip
\noindent\emph{The choice of $S$.}
Write $I'=I(\C')$ and $q=\sum_{V\subseteq I'}a_V\chi_V$.
Choose $S\subseteq I'$ so that
\[
             M=(4n)^{|S|}|a_S|
                =\max_{V\subseteq I'}(4n)^{|V|}|a_V|.
\]
Then $|S|\le d$. The binomial theorem gives
\[
 B\le\sum_V |a_V|
   \le M\left(1+\frac{1}{4n}\right)^{|I'|}\le e^{1/4}M.
\]
Moreover, comparing $S$ with $S\cup V$ in the definition of $M$,
we have $|a_{S\cup V}|\le (4n)^{-|V|}|a_S|$ for every
$V\subseteq I'\setminus S$. Hence
\begin{equation}\label{eq:coefficient-tail}
        \sum_{V\supsetneq S}|a_V|\le(e^{1/4}-1)|a_S|.
\end{equation}
Fix any $z\in\{-1,1\}^{I'\setminus S}$. The coefficient of $\chi_S$
in the restriction $y\mapsto q(y,z)$ is
\[
       a_S+\sum_{V\supsetneq S} a_V\chi_{V\setminus S}(z).
\]
Its absolute value is, by~\eqref{eq:coefficient-tail}, at least
$(2-e^{1/4})|a_S|$. It follows that
\[
 \max_y |q(y,z)|
 \ge (2-e^{1/4})e^{-1/4}(4n)^{-d}B
 \ge \tfrac12(4n)^{-d}B\ge 2^{-hL}B.
\]
Thus, for every $z\in\{-1,1\}^{I'\setminus S}$, we can find
$y\in\{-1,1\}^S$ such that $|q(y,z)|\ge 2^{-hL}B$.
If we choose $y$ uniformly, this happens with probability at least
$2^{-|S|}\ge 2^{-d}$.

This gives the required lower bound after the signs inside $S$ have
been made uniform while the coordinates outside $S$ are held fixed.
To prove~\eqref{eq:level}, however, we need the corresponding
$\mu_A$-probability to be at least $\beta$. We now compare $\mu_A$
with precisely this uniformization of the $S$-coordinates.

\vspace{0.5em}\medskip
\noindent\emph{Comparison of the uniform distribution with $\mu_A$.}
For $i\in I'$ let $R_i x=\flip{x}{i}$. Write $(R_i)_*\mu_A$ for the
law of $R_i X$ when $X$ has law $\mu_A$. Recall from
\eqref{eq:tensor} that
\[
 W_A(x)=\|F_A(x)\|^2
      =\prod_{j\in A}w_K\left(\frac{q_j(x)}{B_j}\right).
\]
Therefore
\[
 \begin{split}
 |W_A(x)-W_A(R_i x)|
 &=\bigl|\|F_A(x)\|^2-\|F_A(R_i x)\|^2\bigr|\\
 &\le \|F_A(x)-F_A(R_i x)\|
       \bigl(\|F_A(x)\|+\|F_A(R_i x)\|\bigr).
 \end{split}
\]
Averaging and applying Cauchy--Schwarz gives
\begin{align*}
 &\E_{\C'}|W_A(x)-W_A(R_i x)|\\
 &\quad\le
 \left(\E_{\C'}\|F_A(x)-F_A(R_i x)\|^2\right)^{1/2}
 \left(\E_{\C'}\bigl(\|F_A(x)\|+\|F_A(R_i x)\|\bigr)^2\right)^{1/2}.
\end{align*}
Since the uniform measure on $\C'$ is invariant under $R_i$, the
second factor is at most $2\|F_A\|_{L^2(\C')}=2\sqrt{Z_A(\C')}$.
We use the small energy to control the total variation distance,
which is half the $\ell^1$ distance between the point masses.
Thus
\[
 \|\mu_A-(R_i)_*\mu_A\|_{\TV}
 =\frac{\E_{\C'}|W_A(x)-W_A(R_i x)|}{2Z_A(\C')}
 \le 2\sqrt{e_i(F_A;\C')}\le 2\sqrt{\varepsilon}.
\]

For $V\subseteq S$ let $R_V$ flip all coordinates in $V$ and put
\[
                \nu=2^{-|S|}\sum_{V\subseteq S}(R_V)_*\mu_A.
\]
For a fixed assignment $z\in\{-1,1\}^{I'\setminus S}$, let
\[
 \mathcal F_z=\{(y,z):y\in\{-1,1\}^S\}
\]
be the corresponding $S$-face. If $x\in\mathcal F_z$, then
\[
 \nu(\{x\})
   =2^{-|S|}\sum_{V\subseteq S}\mu_A(\{R_Vx\})
   =2^{-|S|}\mu_A(\mathcal F_z),
\]
because, as $V$ runs through the subsets of $S$, the points $R_Vx$
run through all vertices of $\mathcal F_z$ exactly once. Hence
$\nu(\mathcal F_z)=\mu_A(\mathcal F_z)$, while conditional on
$\mathcal F_z$ the measure $\nu$ is uniform. Thus the averaging does
not ignore the dependence of $\mu_A$ on $F_A$: it preserves the total
$\mu_A$-mass of each face and only redistributes that mass uniformly
among the vertices of the face. By the first part of the proof, every
$S$-face has at least one vertex at which $|q|\ge2^{-hL}B$, and therefore
\[
                  \nu\{|q|\ge 2^{-hL}B\}\ge 2^{-|S|}.
\]
Each flip preserves total variation distance. Applying the triangle
inequality and the estimate for a single flip gives
$\|\mu_A-(R_V)_*\mu_A\|_{\TV}\le 2|V|\sqrt\varepsilon$.
Thus $\|\mu_A-\nu\|_{\TV}\le 2d\sqrt{\varepsilon}$ and
\[
 \mu_A\{|q|\ge 2^{-hL}B\}
       \ge 2^{-d}-2d\sqrt{\varepsilon}=\beta,
\]
where the last equality follows from~\eqref{eq:parameters}.
\end{proof}

We now apply Lemma~\ref{lem:level} to the $q_j$ with $j\notin A$.
We first choose $D\supseteq A$ and then select $A'\subseteq D$
satisfying~\eqref{eq:deletion} with an exponent larger than $P$, which
we denote by $P'$ below. At each step
the number of indices still to be selected decreases by a fixed
proportion depending only on $d$.

\begin{proposition}\label{prop:enlarge}
Suppose that~\eqref{eq:deletion} holds on $\C$ and $r=m-|A|>0$.
Put
\[
         a_d=2h+\frac{2(d+3)}{\beta},\qquad
         P'=P+3L+2a_d KL.
\]
There exist a subcube $\C'\subseteq\C$ obtained by fixing at most
$4dmK/\varepsilon$ additional coordinates and a set $A'\subseteq[m]$
with a choice of scales $B_j$, $j\in A'$, such that
\begin{equation}\label{eq:decrease}
 \begin{aligned}
 m-|A'|&\le (1-\beta/4)r,\\
 \text{equivalently}\qquad
 |A'|&\ge |A|+\frac{\beta}{4}(m-|A|).
 \end{aligned}
\end{equation}
and~\eqref{eq:deletion} holds for $\C',A',P'$ in place of $\C,A,P$.
For $j\in A\cap A'$ the scale $B_j$ is unchanged.
\end{proposition}

\begin{proof}
Apply Lemma~\ref{lem:restrict} to obtain $\C'$. For each $j\notin A$
put $B_j=\max_{x\in\C'}|q_j(x)|$. In the rest of the proof write
$Z_H=Z_H(\C')$ and $\mu_A=\mu_{A,\C'}$.

\vspace{0.5em}\medskip
\noindent\emph{Choosing $D$.}
For $x\in\C'$ put
\[
 T(x)=\{j\in[m]\setminus A: |q_j(x)|\ge 2^{-hL}B_j\}.
\]
By Lemma~\ref{lem:level}, $\E_{\mu_A}|T(x)|\ge\beta r$. Since
$|T(x)|\le r$, we have
\[
 \beta r\le \E_{\mu_A}|T(x)|
    \le \frac{\beta r}{2}+r\,\mu_A\{|T(x)|\ge\beta r/2\}.
\]
There are at most $2^r$ possible values of $T(x)$. Hence there is
a fixed $T\subseteq[m]\setminus A$. Write
$\mathcal E_T=\{x\in\C':T(x)=T\}$. Then
\begin{equation}\label{eq:T-choice}
         t:=|T|\ge\frac{\beta r}{2},\qquad
         \mu_A(\mathcal E_T)\ge 2^{-r}\frac{\beta}{2}.
\end{equation}
In particular, throughout $\mathcal E_T$ the same set $T$ of $t$
polynomials satisfies the lower bound. We need no independence among
them.

Put $D=A\cup T$. On $\mathcal E_T$, for every $j\in T$ we have
$|q_j(x)|/B_j\ge2^{-hL}$. Hence the first inequality in
\eqref{eq:weight} gives
\[
 w_K\left(\frac{q_j(x)}{B_j}\right)
   \ge\left|\frac{q_j(x)}{B_j}\right|^{2K}
   \ge 2^{-2hLK}.
\]
Thus every factor of $W_T$ has this lower bound on $\mathcal E_T$.
Consequently,
\begin{equation}\label{eq:extension}
 \frac{Z_D}{Z_A}=\E_{\mu_A}W_T(x)
       \ge \mu_A(\mathcal E_T)\,2^{-2hLKt}
       \ge 2^{-r-d-2}\,2^{-2hLKt}
       \ge 2^{-a_d KLt},
\end{equation}
where the bound on $\mu_A(\mathcal E_T)$ and the inequality
$r\le2t/\beta$ come from~\eqref{eq:T-choice}; hence
$r+d+2\le(d+3)r\le 2(d+3)t/\beta$, and we also used $KL\ge1$.
We cannot simply take $A'=D$, since we do not know whether $D$
satisfies~\eqref{eq:deletion}. We shall choose $A'$ by the maximality
argument below and then compare $A'$ with $D$
to estimate $|A'|$.

\vspace{0.5em} \medskip
\noindent\emph{Choosing $A'$.}
For any $H\subseteq D$, the desired inequality
$Z_{H\setminus U}\le 2^{P'|U|}Z_H$ can be written as
\[
       2^{P'|H\setminus U|}Z_{H\setminus U}
                    \le 2^{P'|H|}Z_H,\qquad U\subseteq H.
\]
We therefore choose $A'\subseteq D$ maximizing
\[
                        2^{P'|H|}Z_H,\qquad H\subseteq D.
\]
Comparison with $A'\setminus U$ gives~\eqref{eq:deletion} for $A'$
with parameter $P'$.

Now we need to check that passing from $D$ to the maximizing set $A'$
has not reduced the size of $D$ too much.
Put $U_0=D\setminus A'$. Comparing $A'$ with $D$ and
using~\eqref{eq:extension}, we obtain
\[
        Z_{A'}\ge 2^{P'|U_0|}Z_D
                \ge 2^{P'|U_0|-a_d KLt}Z_A.
\]
On the other hand, $A'\cap A=A\setminus(U_0\cap A)$.
Since each factor of $W_{A'}$ is at most one, we can omit the
factors with indices in $A'\setminus A$ to obtain
\[
 Z_{A'}\le Z_{A\setminus(U_0\cap A)}
      \le 2^{(P+3L)|U_0\cap A|}Z_A
      \le 2^{(P+3L)|U_0|}Z_A.
\]
Here we used~\eqref{eq:inherited} for the whole set $U_0\cap A$ and
$\log(8m)\le 3L$. Combining the two estimates yields
\[
         2a_d KL|U_0|=(P'-P-3L)|U_0|\le a_d KLt.
\]
Thus $|U_0|\le t/2$. Although $A'$ need not contain $A$, we have
\[
          |A'|-|A|=t-|U_0|\ge t/2\ge\beta r/4.
\]
This proves~\eqref{eq:decrease}.
\end{proof}

\begin{remark}\label{rem:strategy}
Our train of thought was the following. We would like to take
$A=[m]$ and have~\eqref{eq:deletion} on the whole cube $Q_n$.
We therefore start with $A=\varnothing$ and apply the above
procedure repeatedly to enlarge the family. In doing so, we are
naturally led to estimate $Z_D/Z_A$ from below, as in~\eqref{eq:extension}.
For this it suffices to have a lower bound for the $\mu_A$-measure
of the set on which $|q|$ is large, as in~\eqref{eq:level}.

It is difficult to work directly with $\mu_A$, whereas the same
estimate is much easier for the uniform measure. This is why we
want the relative influence $e_i(F_A;\C')$ of each free coordinate to
be small. We can then
choose the signs in $S$ uniformly with little change in the measure
of the set in~\eqref{eq:level}. To obtain small influences we take
a random restriction. The price we pay is the loss of one dimension
(one free coordinate) each time we reveal a coordinate. We shall see in the next section
that we can afford this loss.
\end{remark}

\section{Completion of the proof}\label{sec:completion}

\begin{proof}[Proof of Theorem~\ref{thm:main}]
Put
\[
 J=\lceil\log(2m)\rceil,\qquad R=\left\lceil\frac{4J}{\beta}\right\rceil.
\]
We first keep $b\ge 2$ and $K\ge 1$ arbitrary. Start with $\C=Q_n$,
$A=\varnothing$ and $P=0$. Apply Proposition~\ref{prop:enlarge} as
long as $|A|<m$. After each application we replace $\C,A,P$ by
$\C',A',P'$. For indices in $A\cap A'$ the $B_j$ are unchanged.
An index which was removed at an earlier step is treated like any
other index outside the current family.

By~\eqref{eq:decrease}, we have $A=[m]$ after at most $R$ steps, since
\[
              m(1-\beta/4)^R\le m e^{-\beta R/4}\le m e^{-J}<1.
\]
Denote the final cube again by $\C$ and write $I=I(\C)$. We have
$A=[m]$ and
\begin{equation}\label{eq:iteration}
           n-|I|\le \frac{4dmKR}{\varepsilon},
           \qquad P\le R(3L+2a_d KL).
\end{equation}

\medskip
\noindent\emph{The choice of $b$ and $K$.}
If $\mu_A(E_A)\ge1/2$,  where $E_A$ was introduced in \eqref{EA}, then Lemma~\ref{lem:edges} gives
$|I|\le 8(1+b^2)dmK$. In view of~\eqref{eq:iteration}, we can
take $b^2$ as large as $R$ and still have $n\lesssim_d mKR$.
By~\eqref{eq:goodset}, to ensure $\mu_A(E_A)\ge1/2$ it suffices
to have
\[
                   m\,2^{P-K^2\log b}\le \tfrac12.
\]
We therefore take
\[
       b=\sqrt R,\qquad
       K=\left\lceil\frac{4(3+2a_d)LR}{\log b}\right\rceil.
\]
Here $b\ge2$, and~\eqref{eq:iteration} gives
\[
 P\le (3+2a_d)KLR\le \tfrac14 K^2\log b.
\]
Since $\tfrac34 K^2\log b\ge L\ge\log(2m)$, it follows that
$\mu_A(E_A)\ge1/2$.

\vspace{0.5em}\medskip
\noindent\emph{The number of free coordinates.}
Every edge of $\C$ is an edge of $Q_n$. Thus for each $x\in E_A$
and $i\in I$ there is a $j\in[m]$ such that
$q_j(x)q_j(\flip{x}{i})<0$. For this same $j$ we have
$|q_j(x)|>b^{-K}B_j$ by the definition of $E_A$.
Applying Lemma~\ref{lem:edges} and adding the fixed coordinates,
we obtain
\begin{equation}\label{eq:final}
 n\le 8(1+R)dmK+\frac{4dmKR}{\varepsilon}
       \lesssim_d mKR
       \lesssim_d mL\,\frac{J^2}{\log(2J)}.
\end{equation}
Indeed, $R\asymp_d J$, $b^2=R$, and $\log b\asymp_d\log(2J)$.

It remains to replace $L$ by $J$. Since $L\lesssim\sqrt n$,
\eqref{eq:final} first gives $\sqrt n\lesssim_d mJ^2$.
Taking logarithms gives $L\lesssim_d J$.
Substituting this into~\eqref{eq:final} proves~\eqref{eq:main}.
Finally, take $m=S_d(n)\le n$. Since $J\le L$ and
$t^2/\log(2t)$ is increasing for $t\ge1$, \eqref{eq:final} gives
\[
 S_d(n)\gtrsim_d \frac{n\log(2L)}{L^3}
          \asymp\frac{n\log\log(4n)}{\log^3(2n)}.\qedhere
\]
\end{proof}

\section*{Acknowledgment of AI use}

The authors used ChatGPT 6.3 Astra (OpenAI) in developing the proof,
in particular the tensor product construction in
Section~\ref{sec:tensor} and the restriction and selection arguments
in Sections~\ref{sec:restriction} and~\ref{sec:selection}.
ChatGPT also assisted in checking the estimates, locating references
and preparing the manuscript. The authors take full responsibility
for the contents of this paper.

\bigskip
\noindent\textbf{Chun-Kai Tseng}\\
Department of Mathematics, Michigan State University, East Lansing, MI 48824, USA\\
\href{mailto:tsengc10@msu.edu}{\texttt{tsengc10@msu.edu}}

\medskip
\noindent\textbf{Alexander Volberg}\\
Department of Mathematics, Michigan State University, East Lansing, MI 48824, USA\\
Max Planck Institute for Mathematics, 53111 Bonn, Germany\\
\href{mailto:volberg@math.msu.edu}{\texttt{volberg@math.msu.edu}}

\end{document}